\documentclass[11pt]{article}

\usepackage[T1]{fontenc}
\usepackage{lmodern}
\usepackage{float}
\usepackage{amsmath, amssymb, amsthm}
\usepackage[margin=2cm]{geometry}
\usepackage{color, graphicx}
\usepackage{multirow}
\usepackage{parskip}
\usepackage{tikz}
\usetikzlibrary{arrows.meta,calc}
\usepackage{subcaption}

\usepackage{etoolbox}
\makeatletter
\patchcmd{\@maketitle}{\LARGE \@title}{\LARGE\bfseries\@title}{}{}

\renewcommand{\@seccntformat}[1]{\csname the#1\endcsname.\quad}
\makeatother

\definecolor{darkblue}{rgb}{0,0,.5}

\usepackage{hyperref}
\hypersetup{
    colorlinks=true,        
    linkcolor=darkblue,        
    citecolor=darkblue,        
    urlcolor=darkblue         
}

\makeatletter
\def\th@plain{%
    \thm@notefont{}
    \itshape 
}
\def\th@definition{%
    \thm@notefont{}
    \normalfont 
}

\renewenvironment{proof}[1][\proofname]{\par
    \normalfont
    \topsep0\p@\@plus3\p@ \trivlist
    \item[\hskip\labelsep\itshape
    #1\@addpunct{.}]\ignorespaces
}{%
    \qed\endtrivlist
}
\makeatother

\usepackage[capitalize, nameinlink, noabbrev]{cleveref}

\newtheorem{theorem}{Theorem}[section]
\newtheorem{lemma}[theorem]{Lemma}

\newtheorem{proposition}[theorem]{Proposition}
\theoremstyle{definition}
\newtheorem{definition}[theorem]{Definition}
\newtheorem{example}[theorem]{Example}
\newtheorem{remark}[theorem]{Remark}
\newtheorem{exercise}[theorem]{Exercise}

\usepackage[shortlabels]{enumitem}

\usepackage{empheq}
\definecolor{myblue}{rgb}{.8, .8, 1}

\usepackage[numbers,sort&compress]{natbib}

\bibpunct[, ]{[}{]}{,}{n}{,}{,}
\newcommand{\R}{\mathbb{R}}

\newcommand{\dist}{\mathbf{d}}

\newcommand{\ballc}{\overline{\mathbb{B}}}

\theoremstyle{plain}

\title{How Sharply Should a Runner Turn?\\ Optimal Control, a Speed Limit, and a Hanging Chain}
\author{
Hassan Saoud\thanks{Department of Mathematics and Natural Sciences, Gulf University for Science and Technology, P.O. Box 7207, Hawally 32093, Kuwait. Email: \texttt{saoud.h@gust.edu.kw}.}
\and
Wassim Daher\thanks{Department of Mathematics and Natural Sciences, Gulf University for Science and Technology, P.O. Box 7207, Hawally 32093, Kuwait.}
}

\begin{document}
\date{}
\maketitle
\begin{abstract}
A football player running at top speed must change direction. Should he keep his speed and curve, or slow down and turn faster? In our model his push is bounded, a drag slows him down, and his speed cannot exceed a top speed, so that his velocity obeys a sweeping process. Without drag, the best velocity path is a heavy chain in a circular cup whose wall is the speed limit. The chain can rest on the wall only up to 60 degrees, because a wall can push but cannot pull. A dual certificate turns this picture into a proof, and bending the chain off the wall proves the converse. A straight shortcut would wrongly suggest 70.5 degrees. Drag lowers the angle, and the same arguments tell how long a runner should keep his speed. Exercises, a teaching guide and a short code complete the article.
\end{abstract}

\vspace{0.5cm}


\section{Introduction}
\label{sec:Introduction}

\begin{figure}[H]
\centering
\includegraphics[width=0.6\textwidth]{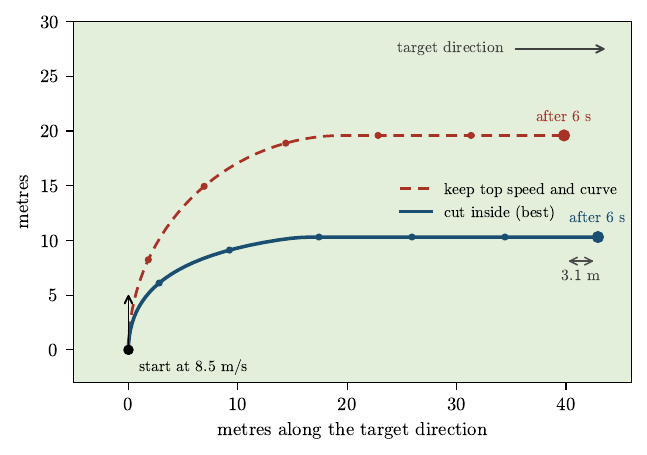}
\caption{Two ways to turn through $90^\circ$ at top speed, for the player of our example. Dots mark every second. The best turn slows down first, and after 6 s it is 3.1 m further along the target direction.}
\label{fig:twoturns}
\end{figure}

Players in team sports change direction all the time. A defender who sees a through ball must turn and chase it, and a winger who loses the ball must turn back. At top speed the question is easy to ask. Should the player keep his speed and run along a curve, or slow down, turn faster, and accelerate again? To make the question precise, fix a direction and a time $t$. Which turn takes the runner furthest in that direction by the time $t$? Reaching the new direction as soon as possible is another question, with another answer (Exercise~\ref{ex:align}). \Cref{fig:twoturns} shows both choices for a turn through $90^\circ$. The answer is not obvious. We will see that it depends on the angle, and on the time the player has.

Mathematical models of running go back to Keller~\cite{Keller1973,Keller1974}. He described a runner by a bounded propulsive force and a resistance proportional to the velocity, and computed optimal strategies for races on a straight line. In~\cite{AftalionBonnans2014,Aftalion2017}, the authors refined this model with the energy of the runner, and in~\cite{AftalionMartinon2019} the authors studied races on a curved track. Optimal pacing is also a classical topic in the teaching of physics~\cite{Reardon2013}.

In the plane, the direction of the velocity matters as much as its size. In~\cite{CarozzaJohnsonMorgan2010}, the authors found the fastest path of a baserunner with a bounded acceleration and no speed limit: his velocity follows catenaries, the curves of hanging chains. In football, the regions that each player reaches first are the basis of dominant regions~\cite{TakiHasegawaFukumura1996} and of pitch-control models~\cite{Spearman2017}. Several motion models of players have been tested on tracking data. In~\cite{Narizuka2023}, the authors tested the drag model of~\cite{FujimuraSugihara2005}, and in~\cite{Renkin2022}, the authors tested a model with a constant acceleration and a speed limit.

A real runner also has a top speed. At top speed he moves like the Dubins vehicle~\cite{Dubins1957}, a point that moves at constant speed along curves of bounded curvature. Its shortest paths join circular arcs and segments, and in~\cite{Johnson1974} the author recovered them from the maximum principle. In~\cite{BhatVenkatraman2009}, the authors solved planar turns with a bounded acceleration and no speed limit. Our runner can also slow down, and so trade speed for curvature. The question is when the circular arc of the Dubins vehicle remains the best turn.

With a top speed, the turning problem becomes an optimal control problem with a state constraint, a subject that is hard to illustrate in a course. We show that here the state constraint has a simple mechanical meaning. The best velocity path is a heavy chain resting in a circular cup. The wall of the cup is the speed limit, and the multiplier of the constraint is the push of the wall. The other multiplier, the price of velocity, is the tension of the chain. It measures what a change of the initial velocity is worth (Exercise~\ref{ex:price}). A chain lying on the wall from the bottom can rest there only up to $60^\circ$ (Lemma~\ref{lem:wall}). A dual certificate, which we prove in full in a few lines, turns this picture into a proof (Theorem~\ref{thm:cert}). Conversely, bending the slide inwards shows that beyond $60^\circ$ the runner gains by leaving the speed limit (Proposition~\ref{prop:bend}). A straight cut would suggest $70.5^\circ$ instead, and the gap between the two numbers is itself a lesson.

In this model, the answer to our question depends on the time the runner has. Suppose that his velocity makes the angle $\varphi$ with the target direction. Without drag, he should slide along the speed limit at every horizon when $\varphi\le60^\circ$. When $60^\circ<\varphi<90^\circ$, he should slide only up to an explicit time, and then cut inside. When $\varphi\ge90^\circ$, he should leave the speed limit at once (Theorem~\ref{thm:slidetime}). Drag lowers both angles, to $23.1^\circ$ and $31.8^\circ$ for the player of our example. If the chance that the ball comes in the next moment never changes, a runner who does not know when it arrives should keep his speed in sharper turns. With other laws of arrival this can fail, even when the mean arrival time is the same (Exercise~\ref{ex:arrival}).

The results come from our research paper~\cite{SaoudDaher2026}, and this article is written for teaching. Everything about slides is proved in the article or in its supplementary material, an instructor's guide. The certificate (Theorem~\ref{thm:cert}) and the $60^\circ$ rule (Theorem~\ref{thm:rule}) are proved here, and the sliding test at every horizon, with drag (Theorem~\ref{thm:slidetime}), in the guide. From~\cite{SaoudDaher2026} we cite the existence and uniqueness of motions, the window and the existence of the time lost. We also cite the best motion once the slide fails, and the minimum time to a far point. Section~\ref{sec:course} suggests how to use the article in a course, and a short code computes every number.

The layout of the article is as follows. Sections~\ref{sec:model} to~\ref{sec:rule} present the model, the chain and the $60^\circ$ rule. Sections~\ref{sec:drag} to~\ref{sec:slide} add the drag, the time lost in a turn and the answer at every horizon, and Section~\ref{sec:ball} turns to a race for the ball. Section~\ref{sec:course} is a guide for teaching, and Section~\ref{sec:exercises} contains the exercises. The supplementary material is an instructor's guide, with the solutions of all the exercises, the proofs for the case with drag and two projects. Appendix~\ref{app:code} describes the code that comes with it.

\section{A Runner as a Sweeping Process}
\label{sec:model}

In this section we present the model of~\cite{SaoudDaher2026} and the change of viewpoint on which the article rests. Throughout the article, a player has a position $p\in\R^2$ and a velocity $v\in\R^2$. He pushes with a force per unit mass $u$ of size at most $\alpha>0$. A drag with coefficient $\beta\ge0$ slows him down, and his speed cannot exceed a top speed $s>0$. We write $K=\ballc(0,s)$ for the disc of admissible velocities, and $V=\alpha/\beta$ for the speed at which the drag balances the full push ($V=\infty$ when $\beta=0$). We assume throughout that
\begin{equation}\tag{S}\label{S}
s<V,
\end{equation}
since otherwise the top speed never matters. The plane is no restriction: a runner in space would gain nothing from the third dimension (Exercise~\ref{ex:space}).

\begin{definition}[The law of the runner]\label{def:law}
The velocity obeys
\begin{equation}\label{eq:law}
\dot v+\beta v+N_K(v)\ni u,\qquad |u|\le\alpha,
\end{equation}
where $N_K(v)$ is the normal cone of $K$ at $v$: it is $\{0\}$ when $|v|<s$, and the ray $\{\mu v:\ \mu\ge0\}$ when $|v|=s$ (Exercise~\ref{ex:cone}). The position follows $\dot p=v$.
\end{definition}

The law~\eqref{eq:law} is a controlled sweeping process in the sense of Moreau~\cite{Moreau1977}. Below top speed it is the classical drag law $\dot v=u-\beta v$. At top speed, the normal cone cancels the outward part of the push, and the velocity stays in $K$. The operator $\beta I+N_K$ is maximal monotone. Readers new to this notion only need the following consequences.

\begin{proposition}[{\cite[Theorem 3.1]{SaoudDaher2026}}]\label{prop:wellposed}
\begin{enumerate}
\item For every measurable push with $|u|\le\alpha$ and every $v_0\in K$, the law~\eqref{eq:law} has a unique Lipschitz solution with $v(0)=v_0$.
\item A Lipschitz velocity path comes from some push exactly when it stays in $K$ and $|\dot v+\beta v|\le\alpha$ almost everywhere.
\item If two velocity paths have the same push, then $|v(t)-v'(t)|\le e^{-\beta t}|v(0)-v'(0)|$.
\end{enumerate}
\end{proposition}

Part (i) follows from the theory of maximal monotone operators~\cite{Brezis1973}. Parts (ii) and (iii) are Exercises~\ref{ex:topspeed} and~\ref{ex:contraction}. By (ii), we may describe a motion by its velocity alone. We call a Lipschitz velocity path \emph{admissible} when $|v|\le s$, and its \emph{effective push} $w=\dot v+\beta v$ satisfies $|w|\le\alpha$ almost everywhere. The effective push is the push minus the reaction of the speed limit.

The key observation of the article is that the position is not needed. Fix a unit vector $e$, the direction of the target. Integrating $\dot p=v$ gives, for every motion and every $t\ge0$,
\[
\langle e,p(t)-p_0\rangle=\int_0^t\langle e,v(\tau)\rangle\,d\tau .
\]
The progress along $e$ is therefore the area under the component of the velocity along $e$. To go as far as possible along $e$, a runner must keep his velocity as close to $se$ as possible, for as long as possible. In the rest of the article we study the path of the velocity inside $K$. We call the time $t$ at which the progress is measured the \emph{horizon}, and we write $J(t)$ for the largest progress along $e$ at the horizon $t$.

At first the top speed does not matter. We write $A(t)=(1-e^{-\beta t})/\beta$, and $A(t)=t$ when $\beta=0$.

\begin{proposition}[{\cite[Theorem 3.2(c)]{SaoudDaher2026}}]\label{prop:disc}
Let $\beta>0$ and $|v_0|\le s$, and put
\[
t^*=\frac1\beta\ln\frac{V-|v_0|}{V-s}.
\]
For $0\le t\le t^*$, the set of positions reachable at time $t$ is the disc with centre $p_0+A(t)v_0$ and radius $V\bigl(t-A(t)\bigr)$.
\end{proposition}

This is Exercise~\ref{ex:window}. Before $t^*$, no push can bring the speed above $s$, so the speed limit is invisible, and the reach is the drag disc of~\cite{FujimuraSugihara2005,Bakolas2014}. In our examples we use the player of~\cite{SaoudDaher2026}, with $s=8.5$~m/s, $\alpha=7$~m/s$^2$ and $\beta=0.7$~s$^{-1}$, so that $V=10$~m/s. For comparison we also use a runner without drag, with $s=8$~m/s and $\alpha=4$~m/s$^2$. From rest, the window of the first player is $t^*=2.71$~s.

\section{The Velocity Path Is a Hanging Chain}
\label{sec:chain}

In this section the drag is zero, $\beta=0$. By Proposition~\ref{prop:wellposed}, the admissible velocity paths are then the paths in $K$ that move with speed at most $\alpha$. We look for the one that maximizes the progress $\int_0^t\langle e,v\rangle\,d\tau$ along $e$ at a fixed time $t$.

Think of the velocity path as a chain whose links are labelled by time. The link of the time $\tau$ sits at $v(\tau)$, at the distance $\ell=\alpha\tau$ from the first link along the chain, so the chain has length $\alpha t$. Two links at the distance $d\ell$ along the chain are at most $d\ell$ apart in the plane, because $|\dot v|\le\alpha$. They may be closer, so the chain may fold or pile up, but it cannot stretch. We call such a chain \emph{relaxed}. Give it the weight $1/\alpha$ per unit length, and let gravity pull along $e$. The potential energy of the link of the time $\tau$ is then $-\langle e,v(\tau)\rangle\,d\tau$, so the energy of the chain is minus the progress. Where the chain piles up at one point, the velocity stays there: the runner runs straight.

\begin{proposition}[{\cite[Corollary 5.5]{SaoudDaher2026}}]\label{prop:chain}
Let $\beta=0$. Maximizing the progress along $e$ at time $t$ over admissible velocity paths from $v_0$ is the problem of finding the position of least energy of a relaxed heavy chain. The chain has length $\alpha t$ and weight $1/\alpha$ per unit length. It has one end at $v_0$, and lies in the cup $K$ under gravity in the direction $e$.
\end{proposition}

The proof is the description above. The next statement goes back to~\cite{CarozzaJohnsonMorgan2010}.

\begin{proposition}[{\cite{CarozzaJohnsonMorgan2010}, \cite[Corollary 5.5]{SaoudDaher2026}}]\label{prop:catenary}
Where the chain does not touch the wall, it is a catenary whose axis points along $e$, or a segment parallel to $e$.
\end{proposition}

Exercise~\ref{ex:catenary} derives this shape for the free arcs of a motion that Theorem~\ref{thm:cert} certifies, and Exercise~\ref{ex:geodesic}(b) derives it from a first variation. Without the cup, this is the picture of~\cite{CarozzaJohnsonMorgan2010}. The cup, that is, the top speed, adds a wall on which the chain can rest. The next section asks where it can rest.

\begin{figure}[H]
\centering
\includegraphics[width=0.84\textwidth]{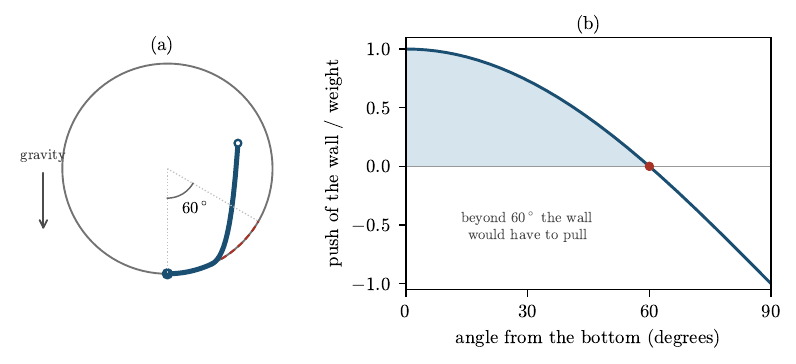}
\caption{(a) Without drag, the best velocity path is a heavy chain in a cup whose wall is the speed limit. It rests on the wall near the bottom and hangs freely above. (b) The push of the wall on a chain lying on it from the bottom, divided by the weight per unit length. It vanishes at $60^\circ$.}
\label{fig:chain}
\end{figure}

\section{The \texorpdfstring{$60^\circ$}{60-Degree} Rule}
\label{sec:rule}

Section~\ref{sec:chain} turned the best velocity path into a heavy chain. In this section we ask where the chain can rest on the wall, and we prove the $60^\circ$ rule for a completed turn. We start with a computation of classical statics.

\begin{lemma}[A chain on the wall of a cup]\label{lem:wall}
A perfectly flexible uniform chain, of weight $q$ per unit length, lies on the inside of a smooth circle of radius $s$, from the bottom up to the angle $\theta_1$. Gravity points towards the bottom. Its bottom end carries no tension, and at $\theta_1$ it may continue or be held, the pull being tangent to the circle. Then at the angle $\theta\in[0,\theta_1]$ its tension is $T(\theta)=qs(1-\cos\theta)$, and the push of the wall towards the centre, per unit length, is
\[
N(\theta)=q(2\cos\theta-1).
\]
Since a wall can push but not pull, this is possible only if $\theta_1\le60^\circ$.
\end{lemma}

\begin{proof}
The proof balances the forces on a short piece of chain, first along the circle and then across it.

\textit{Step 1.} At the angle $\theta$ from the bottom, the point of the circle is $s(\sin\theta,-\cos\theta)$. The unit tangent is $\hat t=(\cos\theta,\sin\theta)$, the inward normal is $\hat n=(-\sin\theta,\cos\theta)$, and $d\hat t/d\ell=\hat n/s$, where $\ell$ is the arc length.

\textit{Step 2.} A short piece of chain is in equilibrium, so $d(T\hat t)/d\ell+q(0,-1)+N\hat n=0$. Since the wall is smooth, it acts only along $\hat n$. Moreover $q(0,-1)=-q\sin\theta\,\hat t-q\cos\theta\,\hat n$.

\textit{Step 3.} The tangential part gives $dT/d\ell=q\sin\theta$. With $d\ell=s\,d\theta$ and $T(0)=0$, we obtain $T(\theta)=qs(1-\cos\theta)$.

\textit{Step 4.} The normal part gives $T/s-q\cos\theta+N=0$, so $N=q\cos\theta-q(1-\cos\theta)=q(2\cos\theta-1)$.

\textit{Step 5.} Therefore $N\ge0$ on $[0,\theta_1]$ exactly when $\cos\theta_1\ge1/2$, that is, $\theta_1\le60^\circ$.
\end{proof}

The push of the wall weakens as the chain rises. The tension pulls the chain inwards more and more, while gravity presses it against the wall less and less. At $60^\circ$ the two balance, and above it the wall would have to pull. \Cref{fig:chain}(b) shows $N$.

\begin{theorem}[The $60^\circ$ rule]\label{thm:rule}
Let $\beta=0$ and $\omega=\alpha/s$. Consider a runner at top speed whose velocity makes the angle $\varphi\in[0,180^\circ)$ with $e$. Let him slide along the speed limit until his velocity points along $e$, and then run straight. If $\varphi\le60^\circ$, this motion is the only one that goes furthest along $e$, for every horizon $t\ge\varphi/\omega$. If $\varphi>60^\circ$, it is not optimal for these horizons.
\end{theorem}

Lemma~\ref{lem:wall} explains the number $60^\circ$. A runner who slides has a velocity path lying on the wall of the cup, with its end piled at the bottom, where the velocity is $se$. The wall can carry this chain only up to $60^\circ$. We prove the first part of Theorem~\ref{thm:rule} below with a dual certificate, and the second part with a first variation (Proposition~\ref{prop:bend}). When $\varphi>60^\circ$, the best runner in fact first cuts inside, and so starts by slowing down~\cite[Corollary 6.2]{SaoudDaher2026}.

The certificate works like a Lagrange multiplier. It uses two functions of time, the \emph{price of velocity} $\lambda$ and the \emph{price of the speed limit} $\eta$. When they satisfy three conditions, an integration by parts shows that no motion makes more progress than the candidate.

\begin{theorem}[Dual certificate]\label{thm:cert}
Let $v^*$ be an admissible velocity path on $[0,t]$ from $v_0$, with effective push $w^*$. Assume that a Lipschitz function $\lambda:[0,t]\to\R^2$ and a bounded measurable function $\eta:[0,t]\to\R^2$ satisfy, at almost every time,
\begin{enumerate}
\item $\dot\lambda=\beta\lambda-e+\eta$, with $\lambda(t)=0$,
\item $\eta\in N_K(v^*)$,
\item $\langle\lambda,w^*\rangle=\alpha|\lambda|$.
\end{enumerate}
Then no admissible velocity path from $v_0$ makes more progress along $e$ at the horizon $t$ than $v^*$. If, in addition, $\eta$ does not vanish at almost every time when $\lambda$ does, then $v^*$ is the only path that makes this progress.
\end{theorem}

\begin{proof}
Let $v$ be admissible from $v_0$, with effective push $w=\dot v+\beta v$. By (i), and since $\lambda(t)=0$, an integration by parts gives
\begin{equation}\label{eq:duality}
\int_0^t\langle e,v\rangle\,d\tau=\int_0^t\langle\beta\lambda+\eta-\dot\lambda,v\rangle\,d\tau=\langle\lambda(0),v_0\rangle+\int_0^t\langle\lambda,w\rangle\,d\tau+\int_0^t\langle\eta,v\rangle\,d\tau .
\end{equation}
Now $\langle\lambda,w\rangle\le\alpha|\lambda|$, because $|w|\le\alpha$. By (ii), $\eta$ is zero or a nonnegative multiple of $v^*$, with $|v^*|=s$, so $\langle\eta,v\rangle\le s|\eta|$. For $v=v^*$ both inequalities are equalities, by (iii) and (ii). So the progress of $v$ is at most $\langle\lambda(0),v_0\rangle+\int_0^t(\alpha|\lambda|+s|\eta|)\,d\tau$, which is the progress of $v^*$.

Suppose now that $v$ is also a maximizer. Then both inequalities are equalities almost everywhere. Where $\lambda\neq0$, this forces $w=\alpha\lambda/|\lambda|=w^*$. Where $\lambda=0$, we have $\eta\neq0$, and $\langle\eta,v\rangle=s|\eta|$ forces $v=s\eta/|\eta|=v^*$. Let $d=v-v^*$. On the first set $\dot d=-\beta d$ almost everywhere. On the second set $d=0$. At a point of this set that is not isolated and where $d$ is differentiable, $\dot d$ is a limit of difference quotients between zeros of $d$, so $\dot d=0$. The isolated points are countable, so $\dot d=0=-\beta d$ almost everywhere on the second set too. Since $d(0)=0$, we get $d=0$.
\end{proof}

\begin{proof}[Proof of the first part of Theorem~\ref{thm:rule}]
Let $\varphi\le60^\circ$ and $t\ge\varphi/\omega$. On the slide, the angle of the velocity is $\theta=\varphi-\omega\tau$. Let $\nu(\theta)$ be the unit vector at the angle $\theta$ from $e$, and $\hat t(\theta)$ the unit tangent in the direction of the turn, so that $v^*=s\nu(\theta)$ and $w^*=\dot v^*=\alpha\hat t(\theta)$. On the slide we take
\[
\lambda=\frac{1-\cos\theta}{\omega}\,\hat t(\theta),\qquad \eta=(2\cos\theta-1)\,\nu(\theta),
\]
and on the straight run we take $\lambda=0$ and $\eta=e$. Then $\lambda$ is Lipschitz, vanishes at $t$, and is continuous at the end of the slide. A direct differentiation gives $\dot\lambda=-e+(2\cos\theta-1)\nu(\theta)$ on the slide (Exercise~\ref{ex:certify}), and $\dot\lambda=0=-e+e$ on the straight run, so (i) holds. Condition (ii) holds because $2\cos\theta-1\ge2\cos\varphi-1\ge0$ on the slide, and $v^*=se$ on the straight run. On the slide, $w^*$ is a nonnegative multiple of $\lambda$, so (iii) holds. Finally $\lambda=0$ only on the straight run and at one instant, and there $\eta\neq0$. By Theorem~\ref{thm:cert}, the slide is the only optimal motion.
\end{proof}

\paragraph{Why $60^\circ$, and not $70.5^\circ$.} To see that the slide fails beyond $60^\circ$, we bend it inwards.

\begin{proposition}[Bending a slide without drag]\label{prop:bend}
Let $\beta=0$, $v_0=s\nu(\varphi)$ and $t>0$, and let $\vartheta=\max(\varphi-\omega t,0)$ be the angle where the slide ends. For a smooth $h\ge0$ that vanishes near $\vartheta$ and near $\varphi$, bend the slide to the curve $(s-\varepsilon h(\theta))\,\nu(\theta)$, and follow it with $|\dot v|=\alpha$. Use the time saved to slide on, or to run straight if $\vartheta=0$. Then the progress at the horizon $t$ changes by
\begin{equation}\label{eq:bend}
-\frac{\varepsilon s}{\alpha}\int_\vartheta^\varphi h(\theta)\,(2\cos\theta-\cos\vartheta)\,d\theta+O(\varepsilon^2).
\end{equation}
\end{proposition}

\begin{proof}
Write $c_\varepsilon(\theta)=(s-\varepsilon h(\theta))\nu(\theta)$. Without drag, time is arc length divided by $\alpha$. The bent curve has the length element $|c_\varepsilon'|\,d\theta=\bigl(s-\varepsilon h+O(\varepsilon^2)\bigr)d\theta$, so it saves the time $(\varepsilon/\alpha)\int h\,d\theta+O(\varepsilon^2)$. Along it, $\langle e,c_\varepsilon\rangle|c_\varepsilon'|=(s-\varepsilon h)^2\cos\theta+O(\varepsilon^2)$, so its progress changes by $-(2\varepsilon s/\alpha)\int h\cos\theta\,d\theta+O(\varepsilon^2)$. The time saved is spent near the angle $\vartheta$, where $\langle e,v\rangle=s\cos\vartheta+O(\varepsilon)$, and it adds $(\varepsilon s/\alpha)\cos\vartheta\int h\,d\theta+O(\varepsilon^2)$. The sum is~\eqref{eq:bend}.
\end{proof}

\begin{proof}[Proof of the second part of Theorem~\ref{thm:rule}]
Let $\varphi>60^\circ$ and $t\ge\varphi/\omega$, so that $\vartheta=0$. Take $h\ge0$, not zero, supported in $(60^\circ,\varphi)$, where $2\cos\theta-1<0$. By~\eqref{eq:bend}, the bent motion makes more progress than the slide for small $\varepsilon>0$.
\end{proof}

The factor $2\cos\theta-\cos\vartheta$ is the price of the speed limit in the certificate, and for $\vartheta=0$ it is the push of the wall in Lemma~\ref{lem:wall}. Where the wall would have to pull, bending the chain off the wall gains progress. The bent motion still starts by sliding. So it shows that the slide is not optimal, but not what the best motion does.

A straight cut is a tempting alternative. Replacing the arc of angles $[\varphi-\psi,\varphi]$ by its chord changes the progress of a completed turn by
\[
\frac{s^2}{\alpha}\Bigl(\psi-2\sin\tfrac\psi2-2\cos\bigl(\varphi-\tfrac\psi2\bigr)\sin\tfrac\psi2\bigl(1-\cos\tfrac\psi2\bigr)\Bigr)=\frac{s^2\psi^3}{24\,\alpha}\,(1-3\cos\varphi)+O(\psi^4)
\]
(Exercise~\ref{ex:geodesic}). Short straight cuts therefore detect the failure of the slide only beyond $\arccos(1/3)\approx70.5^\circ$, although it fails from $60^\circ$ on. A family of trial paths can detect an improvement and still miss the point where optimality is lost. The best cuts bend towards $se$: their free parts are catenaries (Proposition~\ref{prop:catenary}).

\begin{remark}[The certificate is the statics of the chain]\label{rem:wall}
On the slide, $|\lambda|=s(1-\cos\theta)/\alpha$ is the tension $T$ of Lemma~\ref{lem:wall} for the chain of Section~\ref{sec:chain}, of weight $1/\alpha$ per unit length in a cup of radius $s$. The size of $\eta$ is $\alpha$ times the push $N$ of the wall. Condition (i) is the balance of forces on the chain, $\lambda(t)=0$ says that the free end carries no tension, and (ii) says that the wall can push but not pull. The price $\eta$ is not a force on the runner, however. Along the slide the effective push $w^*$ has size $\alpha$ and keeps the runner at top speed by itself. A runner who pushes with $w^*$ needs no reaction from the speed limit. Still, $\eta$ lies in $N_K(v^*)$, the normal cone that drives the law~\eqref{eq:law}. So one normal cone carries both the reaction in the law of motion and the multiplier of the optimization problem. In the chain picture, it is the wall.
\end{remark}

\begin{remark}[Certificate and maximum principle]\label{rem:pmp}
Conditions (i)--(iii) are those of the maximum principle for problems with state constraints, in the form where the constraint is adjoined directly~\cite{HartlSethiVickson1995}. Condition (i) is the adjoint equation, and $\eta$ is the multiplier of the constraint $|v|\le s$. Condition (ii) says that it acts only when the constraint is active, and with the right sign. Condition (iii) is the maximum condition. In general the multiplier is a measure, and the conditions are only necessary. Here the dynamics is linear and the constraints are convex, so they are also sufficient, as in the theorems of Mangasarian and of Arrow and Kurz~\cite{Mangasarian1966,ArrowKurz1970}. This is why a certificate proves optimality.
\end{remark}

The two prices deserve their names. As multipliers usually do, they measure the sensitivity of the optimal value. The price $\lambda(0)$ bounds what a change of the initial velocity is worth, and $\int_0^t|\eta|\,d\tau$ bounds what a higher top speed is worth (Exercise~\ref{ex:price}).

\section{Drag Lowers the Threshold}
\label{sec:drag}

The $60^\circ$ rule concerns a runner without drag. In this section the drag is positive, $\beta>0$. At top speed the push must compensate the drag along the velocity, and only the rest can turn it. Precisely, at top speed the effective push has the component $\beta s$ along $v$ (Exercise~\ref{ex:turning}). Since its size is at most $\alpha$, its component across $v$ is at most
\[
a_\perp=\sqrt{\alpha^2-\beta^2s^2},
\]
and the velocity turns at the rate at most $\omega=a_\perp/s$. We write $k=\beta s/a_\perp$ for the drag ratio. It is the ratio of the push spent against the drag to the push left for turning. We also write $\gamma\in(0,90^\circ]$ for the angle with $\cos\gamma=\beta s/\alpha$. It is the angle between a velocity $s\nu(\theta)$ at top speed and the push that turns it fastest. We call this push the \emph{sliding push}, $u^*(\theta)=\beta s\,\nu(\theta)+a_\perp\hat t(\theta)$, with $\nu$ and $\hat t$ as in Section~\ref{sec:rule}. Its size is $\alpha$.

\begin{proposition}[The threshold with drag {\cite[Corollaries 5.4 and 6.2]{SaoudDaher2026}}]\label{prop:threshold}
Consider a runner at top speed whose velocity makes the angle $\varphi\in[0,90^\circ)$ with $e$. Let him slide along the speed limit until his velocity points along $e$, and then run straight. This motion is the only way to go furthest along $e$ at every horizon $t\ge\varphi/\omega$ if and only if $\varphi\le\varphi^*(k)$. Here
\[
\varphi^*(k)=\arccos\frac{k^2+1}{\sqrt{(k^2+2)^2+k^2}}-\arctan\frac{k}{k^2+2}.
\]
In particular $\varphi^*(0)=60^\circ$.
\end{proposition}

The ``if'' part follows from Theorem~\ref{thm:cert}, as for Theorem~\ref{thm:rule}, and the ``only if'' part from Proposition~\ref{prop:bendrag} below. On the slide, the price of the speed limit is $M(\theta,0)\,\nu(\theta)$~\cite[Lemma 5.1]{SaoudDaher2026}, where
\begin{equation}\label{eq:M}
M(\theta,\vartheta)=(k^2+2)\cos\theta-k\sin\theta-(k^2+1)\cos\vartheta,
\end{equation}
and $\varphi^*(k)$ is the zero of $M(\cdot,0)$ (Exercise~\ref{ex:threshold}). Without drag, $M(\theta,0)=2\cos\theta-1$.

\begin{example}\label{ex:player}
For the player of our example, $a_\perp=3.6875$~m/s$^2$, $\omega=0.434$~s$^{-1}$ and $k=1.614$, so that $\varphi^*(k)=23.06^\circ$ and $\gamma=31.79^\circ$. The threshold falls as the drag ratio grows, and the open circles of \Cref{fig:slidetime} mark it for several values of $k$.
\end{example}

The drag lowers the threshold because a runner at top speed spends part of his push against the drag. The part left for turning is smaller, so turning at top speed is slower, and cutting inside pays earlier.

\section{The Price of a Turn}
\label{sec:price}

In this section we measure a turn by the time it costs. A runner already at top speed along $e$ gains $st$ in the time $t$, and nobody gains more.

\begin{definition}[Time lost]\label{def:timelost}
The time lost by a motion whose progress at the horizon $t$ is $P(t)$ is $\lim_{t\to\infty}\bigl(t-P(t)/s\bigr)$. The time lost in turning from the velocity $v_0$ towards $e$ is the least of these, $\Delta=\lim_{t\to\infty}\bigl(t-J(t)/s\bigr)$.
\end{definition}

The limit exists, and $J(t)=s(t-\Delta)$ for all large $t$~\cite[Theorem 6.1]{SaoudDaher2026}, where $\Delta$ is called the turning lag. So in the long run the best runner trails a runner who was already at top speed along $e$ by the distance $s\Delta$.

Sliding through the angle $\varphi$ at top speed, then running straight, loses $(\varphi-\sin\varphi)/\omega$~\cite[Corollary 5.4]{SaoudDaher2026}, which is about $\varphi^3/(6\omega)$ for small angles (Exercise~\ref{ex:slide}). By Proposition~\ref{prop:threshold}, this is $\Delta$ exactly when $\varphi\le\varphi^*$.

Without a speed limit the answer is different. Consider the drag law alone, and a runner at the speed $V$ whose velocity makes the angle $\varphi$ with $e$. His reach at the time $t$ is the disc with centre $p_0+A(t)v_0$ and radius $V\bigl(t-A(t)\bigr)$ (Exercise~\ref{ex:window}, with no window). Its support in the direction $e$ is $A(t)V\cos\varphi+V\bigl(t-A(t)\bigr)$, while a runner already heading along $e$ at the speed $V$ covers $Vt$. So the turn costs him the time $A(t)(1-\cos\varphi)$, and $(1-\cos\varphi)/\beta$ in the long run. For small angles this is about $\varphi^2/(2\beta)$.

\begin{figure}[tbp]
\centering
\includegraphics[width=0.84\textwidth]{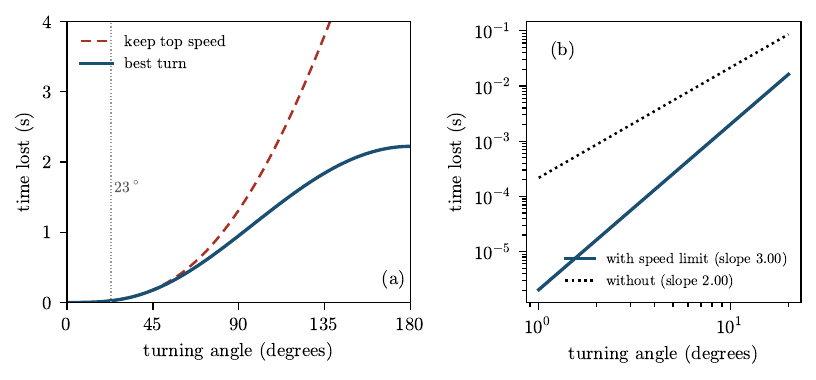}
\caption{(a) The time lost in a turn at top speed, for the player of our example. Below $23^\circ$, keeping top speed is the best turn. Figure~2 of~\cite{SaoudDaher2026} shows the time lost from other initial speeds. (b) Small turns: the time lost grows like the cube of the angle with a speed limit, and like its square without one (drag law, runner at the speed $V$).}
\label{fig:price}
\end{figure}

So small turns cost the cube of the angle with a speed limit, and its square without. \Cref{fig:price}(b) shows this difference, and \Cref{fig:price}(a) shows the time lost in a turn of any angle.

\begin{example}\label{ex:numbers}
For the player of our example, the best turn at top speed loses $0.02$~s at $23^\circ$, $0.18$~s at $45^\circ$ and $0.95$~s at $90^\circ$. It loses $1.84$~s at $135^\circ$ and $2.22$~s for a reversal~\cite[Section 6.1]{SaoudDaher2026}. The turn through $90^\circ$ costs as much as a start from rest (Exercise~\ref{ex:start}): both lose $0.95$~s, and they differ by less than $0.001$~s. Keeping top speed would cost $1.32$~s at $90^\circ$ and $3.80$~s at $135^\circ$. For the runner without drag of Section~\ref{sec:model}, the best turn through $90^\circ$ loses $1.137$~s, against $1.142$~s for keeping top speed. A reversal loses $4$~s (Exercise~\ref{ex:reversal}). Cutting inside pays much more with drag than without.
\end{example}

\section{How Long Should a Runner Slide?}
\label{sec:slide}

The $60^\circ$ rule concerns a completed turn. A runner rarely has that much time, since a pass is often met within a second. In this section we answer the question at every horizon. Throughout, $v_0=s\nu(\varphi)$ is a velocity at top speed, $\theta_t=\max(\varphi-\omega t,0)$ is the angle reached by sliding for the time $t$, and $M$ is the function~\eqref{eq:M}.

\begin{theorem}[The sliding horizon]\label{thm:slidetime}
Let $0<\varphi\le180^\circ$ and $t>0$. At the horizon $t$, sliding, and then running straight if the slide ends before $t$, is optimal exactly when $M(\varphi,\theta_t)\ge0$, and it is then the only optimal motion. Hence the runner should slide at every horizon if $\varphi\le\varphi^*$, exactly up to the horizon
\[
t_{\rm slide}(\varphi)=\frac1\omega\Bigl(\varphi-\arccos\frac{(k^2+2)\cos\varphi-k\sin\varphi}{k^2+1}\Bigr)
\]
if $\varphi^*<\varphi<\gamma$, and at no horizon if $\varphi\ge\gamma$.
\end{theorem}

\emph{Idea of the proof.} When $M(\varphi,\theta_t)\ge0$, the certificate of Section~\ref{sec:rule} still works. On the slide, the price of the speed limit is $M(\theta,\theta_t)\,\nu(\theta)$, and Exercise~\ref{ex:shortslide} carries this out without drag. When $M(\varphi,\theta_t)<0$, bending the slide near its start gains progress, by Proposition~\ref{prop:bendrag} below. The full proof is in the supplementary material.

In~\cite[Corollary 7.3]{SaoudDaher2026}, the converse is proved from the structure of all optimal motions. The first variation used in the guide needs none of it.

The answer has three regimes. Small turns are made at top speed whatever the horizon. Turns between $\varphi^*$ and $\gamma$ start at top speed, but a runner with more than $t_{\rm slide}(\varphi)$ to spare should cut inside. Beyond $\gamma$ the runner should leave the speed limit at once. He could still slide, since the sliding push $\beta s\nu+a_\perp\hat t$ has size exactly $\alpha$ at every heading. What changes at $\gamma$ is the best push. A push $\alpha e$ straight at the target gives the velocity the radial acceleration $\alpha\cos\varphi-\beta s$, which is negative beyond $\gamma$. There, the runner can put his whole push towards the target without being held back by the speed limit. Without drag, $\varphi^*=60^\circ$ and $\gamma=90^\circ$.

The converse rests on bending the slide, as in Section~\ref{sec:rule}. With drag, the speed along a bent path is no longer constant. The main step is to find how fast the runner can follow it.

\begin{proposition}[Bending a slide]\label{prop:bendrag}
Let $v_0=s\nu(\varphi)$, $t>0$ and $\vartheta=\theta_t$. For a smooth $h\ge0$ that vanishes near $\vartheta$ and near $\varphi$, bend the slide to the curve $(s-\varepsilon h(\theta))\,\nu(\theta)$, and follow it with an effective push of size $\alpha$. Use the time saved to slide on, or to run straight if $\vartheta=0$. Then the progress at the horizon $t$ changes by
\[
-\frac{\varepsilon s}{a_\perp}\int_\vartheta^\varphi h(\theta)\,M(\theta,\vartheta)\,d\theta+O(\varepsilon^2).
\]
\end{proposition}

The proof follows that of Proposition~\ref{prop:bend}, with one new step. A push of size $\alpha$ now fixes the time spent per unit of angle along the bent curve, through a quadratic equation that is expanded in $\varepsilon$. The details are in the supplementary material.

Without drag, $a_\perp=\alpha$ and $M(\theta,\vartheta)=2\cos\theta-\cos\vartheta$, which gives Proposition~\ref{prop:bend}. So one function, the price of the speed limit, certifies the slide where it is nonnegative and shows how to beat it where it is negative.

Proposition~\ref{prop:bendrag} decides when the slide is optimal, but not what the best motion does once it fails. In~\cite[Theorem 7.2]{SaoudDaher2026}, we answer this question for every initial velocity and every horizon. The best motion is unique. For short horizons, it is the full push $\alpha e$, as long as this push keeps the speed within the limit. For longer horizons, it has at most three parts: an arc inside the disc, a slide along the speed limit, and a straight run at the velocity $se$. Without drag, the arc is a catenary or a segment (Proposition~\ref{prop:catenary}). The longer the horizon, the closer to $e$ the slide ends. One step of the proof is the comparison of Exercise~\ref{ex:sametime}.

\begin{figure}[H]
\centering
\includegraphics[width=0.6\textwidth]{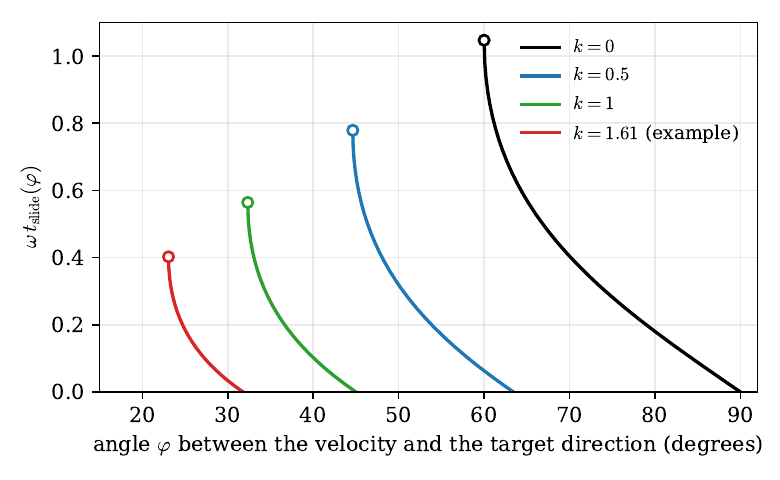}
\caption{The horizon up to which a runner at top speed should slide, times $\omega$, against the angle between his velocity and the target direction. Each curve starts just above $\varphi^*(k)$, where $t_{\rm slide}$ tends to $\varphi^*/\omega$ (open circle, a limit from above). At $\varphi^*$ itself and below, sliding is optimal at every horizon. Each curve ends at $\gamma(k)$, beyond which sliding is optimal at no horizon.}
\label{fig:slidetime}
\end{figure}

\begin{example}\label{ex:slidenumbers}
For the player of our example, $\varphi^*=23.1^\circ$ and $\gamma=31.8^\circ$. For a turn of $25^\circ$ at top speed, sliding is best only when the runner has at most $t_{\rm slide}=0.43$~s, and for a turn of $30^\circ$ at most $0.08$~s. For the runner without drag of Section~\ref{sec:model}, $t_{\rm slide}$ equals $1.14$~s at $65^\circ$, $0.56$~s at $75^\circ$ and $0.36$~s at $80^\circ$. Just after $t_{\rm slide}$ the gain from cutting inside is tiny: $4\times10^{-8}$~m at the horizon $1.5\,t_{\rm slide}$ for the example player turning by $25^\circ$. \Cref{fig:slidetime} shows $t_{\rm slide}$ for several drag ratios.
\end{example}

Theorem~\ref{thm:slidetime} assumes that the runner knows his horizon. If the ball arrives at an exponentially distributed time, the threshold lies strictly between $\varphi^*$ and $\gamma$. It is closer to $\gamma$ the sooner the ball is expected (Exercise~\ref{ex:arrival}).

A runner at top speed should therefore first slide towards any direction less than $90^\circ$ away, at least for short horizons. In the pursuit--evasion game of~\cite{Zhao2025}, by contrast, the pursuer keeps a constant velocity once he reaches top speed. The supplementary material compares the two answers.

\section{Who Reaches the Ball First}
\label{sec:ball}

So far the runner chased a fixed direction. In this section he chases a moving ball, and we model a pass as in~\cite{SaoudDaher2026}. The ball leaves $b_0$ at the time $0$ with the speed $\sigma$ in the direction of the unit vector $e_b$, and friction $\kappa>0$ slows it down:
\begin{equation}\label{eq:ball}
b(t)=b_0+\frac{\sigma}{\kappa}\bigl(1-e^{-\kappa t}\bigr)e_b .
\end{equation}

\begin{definition}[First touch {\cite{SaoudDaher2026,Buzikov2024}}]\label{def:touch}
A player with reach radius $r>0$ can touch the ball at the time $t$ when $\dist\bigl(b(t),R(t)\bigr)\le r$. Here $R(t)$ is his reach, the set of his possible positions at the time $t$. His \emph{first touch} is the smallest such time.
\end{definition}

Who wins a race for the ball depends on how each player is running, and a model that turns players instantly can get it wrong. Consider two defenders and a pass along the line of $e$.

\begin{example}[The farther defender]\label{ex:race}
Let $\beta=0$, let the ball~\eqref{eq:ball} start at the origin with $e_b=e$ and $0<\sigma\le s$, and let both defenders have no delay. The near defender starts at $-ae$ with the velocity $-se$, running away from the ball. The far defender starts at $-be$ with the velocity $se$, where $r<a<b$. Then the far defender touches the ball first if $b-a<2s^2/\alpha$, and the near defender does if $b-a>2s^2/\alpha$. They touch it at the same time if $b-a=2s^2/\alpha$.
\end{example}

Here is why. Let $x(t)$ be the largest coordinate along $e$ that a player can have at the time $t$, and $B(t)=(\sigma/\kappa)(1-e^{-\kappa t})$ the coordinate of the ball. While $x(t)<B(t)-r$, every reachable point lies more than $r$ behind the ball, so the player cannot touch it. At the first time when $x(t)=B(t)-r$, the point $x(t)e$ is reachable by a motion along the axis, and it is at the distance $r$ from the ball. So the first touch is the first time when $x(t)=B(t)-r$. For the far defender, $x(t)=-b+st$. For the near defender, $\langle e,v\rangle$ grows at the rate at most $\alpha$ and never exceeds $s$, so $\langle e,v(\tau)\rangle\le\min(-s+\alpha\tau,s)$, and pushing straight back attains this bound. Hence $x(t)=-a-st+\alpha t^2/2\le-a$ for $t\le2s/\alpha$, and $x(t)=-a+st-2s^2/\alpha$ afterwards. Since $a>r$ and $B\ge0$, the near defender cannot touch the ball before $2s/\alpha$. Let $F(t)=st-B(t)$, which increases strictly from $F(0)=0$ because $\sigma\le s$. Then the far defender touches the ball when $F(t)=b-r$, and the near defender when $F(t)=a-r+2s^2/\alpha$. The smaller threshold is reached first, and both are reached at the same time when $b-a=2s^2/\alpha$.

Only the first crossing matters. Later the whole reach of a player can pass the ball, and he can then no longer touch it. Neither the friction nor the reach radius enters the criterion. The distance $2s^2/\alpha$ is what the near defender gives away by facing the wrong way, and it is large: $32$~m for the runner without drag of Section~\ref{sec:model}. With drag, the reversal of the example player costs $2.22$~s (Example~\ref{ex:numbers}), about $19$~m at top speed. An arrival time that turns players instantly would always declare the near defender the winner.

\begin{remark}[Pitch control is optimistic]\label{rem:pitch}
Pitch-control models~\cite{TakiHasegawaFukumura1996,Spearman2017} need the time a player takes to reach a point $X$. A simple choice keeps the velocity during the reaction delay $\delta$ and then runs straight at top speed. It gives $\delta+|X-c_0|/s$, with $c_0=p_0+\delta v_0$. No motion does better at a point that the player does not pass during his delay (Exercise~\ref{ex:pitch}). Far away, the true time is longer by the time lost in turning towards $X$, up to an error of order $1/|X|$~\cite[Theorem 8.3]{SaoudDaher2026}. Near a player at rest, the true time grows like the square root of the distance (Exercise~\ref{ex:petrov}).
\end{remark}

\section{Using the Article in a Course}
\label{sec:course}

The article suits an advanced undergraduate or a first graduate course in optimal control, convex analysis or mathematical modelling. The prerequisites are linear differential equations, the normal cone and the support function of a disc, Lagrange multipliers, and the first variation of an integral. The proofs use integration by parts for Lipschitz functions and one fact about their zero sets, proved in the text.

We suggest three lectures. The first covers Sections~\ref{sec:model} and~\ref{sec:chain}: the law of the runner, progress as an area, the window and the chain, with Exercises~\ref{ex:start}--\ref{ex:align}, \ref{ex:space} and~\ref{ex:window}. The second covers Section~\ref{sec:rule}: the statics of the chain, the certificate, the bending argument and the trap of straight cuts, with Exercises~\ref{ex:catenary}, \ref{ex:certify}, \ref{ex:price} and~\ref{ex:geodesic}. The third covers Sections~\ref{sec:drag}--\ref{sec:ball}: drag, the time lost, the sliding horizon and the race for the ball, with Exercises~\ref{ex:slide}, \ref{ex:slidetime}, \ref{ex:shortslide}, \ref{ex:touch} and~\ref{ex:petrov}. A shorter course can stop after Section~\ref{sec:rule}. Exercise~\ref{ex:arrival} suits a project for a strong student. It changes the question, and its answer uses all three lectures.

The code turns the article into a computational project. Students can recompute the figures, change the player, and compare the sliding horizon of Theorem~\ref{thm:slidetime} with a simulation of the turn. They can also predict the outcome of Example~\ref{ex:race} before reading the argument. A longer project confronts the two laws of small turns of Section~\ref{sec:price}, the cube with a speed limit and the square without, with tracking data~\cite{Narizuka2023,Renkin2022}.

Two further projects suit strong students. In the first, drag enters the race of Example~\ref{ex:race}, and the speed of the pass can then decide the winner. The second replaces the disc of velocities by an ellipse, which separates the two sources of the $60^\circ$ rule. Both are described in the supplementary material.

\section{Exercises}
\label{sec:exercises}

The exercises go from warm-up to challenge. Their solutions are in the supplementary material, an instructor's guide, and the code of Appendix~\ref{app:code} prints every number used below.

\paragraph{Warm-up.}

\begin{exercise}[A straight start]\label{ex:start}
(a) Without drag, a runner starts from rest and pushes straight along $e$. When does he reach top speed, and how much time has he lost at a time $t\ge s/\alpha$ against a runner already at top speed along $e$? (b) With drag, when does he reach top speed, and how much time has he lost after that?
\end{exercise}

\begin{exercise}[The normal cone of the speed disc]\label{ex:cone}
Show that $N_K(v)=\{0\}$ when $|v|<s$, and $N_K(v)=\{\mu v:\ \mu\ge0\}$ when $|v|=s$. What does the law~\eqref{eq:law} do with a push that points outwards at top speed?
\end{exercise}

\begin{exercise}[Turning at top speed]\label{ex:turning}
At top speed the velocity can only rotate. Show that the effective push $\dot v+\beta v$ has the component $\beta s$ along $v$, and that the fastest turning rate is $\omega=\sqrt{\alpha^2-\beta^2s^2}/s$, reached by a push that needs no reaction.
\end{exercise}

\begin{exercise}[Fastest alignment or most ground?]\label{ex:align}
Let $v_0=s\nu(\varphi)$ with $0<\varphi\le180^\circ$. (a) Find the least time in which the runner can reach the velocity $se$, if he may slow down. Show that the best velocity path is the chord from $v_0$ to $se$, also with drag, and that it takes the time $T_{\rm align}=(2/\beta)\,\mathrm{arsinh}\bigl(k\sin(\varphi/2)\bigr)$, or $(2s/\alpha)\sin(\varphi/2)$ without drag. (b) Show that $T_{\rm align}<\varphi/\omega$. (c) Without drag and for $\varphi=60^\circ$, compare the time lost by the chord, followed by the straight run, with the time lost by the slide. Two coaches who agree on the dynamics can recommend different turns. Which question does each one answer?
\end{exercise}

\paragraph{Core.}

\begin{exercise}[Top speed in a sweeping process]\label{ex:topspeed}
At top speed, write the reaction as $n=\mu v/s$ with $\mu\ge0$. Using $\langle v,\dot v\rangle=0$, show that $|\dot v+\beta v|^2=|u|^2-2\mu\beta s-\mu^2\le\alpha^2$. Deduce Proposition~\ref{prop:wellposed}(ii).
\end{exercise}

\begin{exercise}[Two runners with the same push]\label{ex:contraction}
Prove Proposition~\ref{prop:wellposed}(iii).
\end{exercise}

\begin{exercise}[A runner in space]\label{ex:space}
Let positions and velocities lie in $\R^3$, let $K$ be the ball of radius $s$ centred at $0$, and let the pushes have size at most $\alpha$. Let $\Sigma$ be a plane through $0$ containing $v_0$ and $e$. (a) Show that the orthogonal projection onto $\Sigma$ maps every admissible velocity path from $v_0$ to an admissible velocity path from $v_0$ with the same progress along $e$. (b) Deduce that the third dimension does not increase the best progress along $e$, and that a best motion in $\Sigma$ is a best motion in $\R^3$.
\end{exercise}

\begin{exercise}[The price of a slide]\label{ex:slide}
Show that sliding through the angle $\varphi$ at top speed, then running straight, loses $(\varphi-\sin\varphi)/\omega$. Compute the time lost by the player of our example when he slides through $23^\circ$.
\end{exercise}

\begin{exercise}[The reversal]\label{ex:reversal}
Without drag, a runner at top speed must reverse. Show that $\langle e,v(\tau)\rangle\le\min(-s+\alpha\tau,s)$, deduce that pushing straight back is the best turn, and compute the time lost.
\end{exercise}

\begin{exercise}[The drag disc and the window]\label{ex:window}
For the drag law without speed limit, show that the positions reachable at the time $t$ form the disc with centre $p_0+A(t)v_0$ and radius $V\bigl(t-A(t)\bigr)$. Then prove Proposition~\ref{prop:disc}, and compute $t^*$ for the player of our example from rest and from 5~m/s.
\end{exercise}

\begin{exercise}[The sliding horizon]\label{ex:slidetime}
Without drag, show that $t_{\rm slide}(\varphi)=\bigl(\varphi-\arccos(2\cos\varphi)\bigr)/\omega$ for $60^\circ<\varphi<90^\circ$. Compute it for $s=8$~m/s, $\alpha=4$~m/s$^2$ and $\varphi=75^\circ$, and find its limits as $\varphi\to60^\circ$ and as $\varphi\to90^\circ$.
\end{exercise}

\begin{exercise}[First touch during the window]\label{ex:touch}
Let $\beta>0$, let the player start without delay, and let $t^*$ be as in Proposition~\ref{prop:disc}. Show that, if some $t\le t^*$ satisfies $\bigl|b(t)-p_0-A(t)v_0\bigr|\le r+V\bigl(t-A(t)\bigr)$, then the first such $t$ is the first touch. A player at rest at the origin has the parameters of our example and $r=1$~m. He faces a pass from $(-12,5)$~m at $12$~m/s along the first axis, with $\kappa=0.35$~s$^{-1}$. Compute his first touch, and that of a player who would reach top speed at once.
\end{exercise}

\begin{exercise}[The time to reach a nearby point]\label{ex:petrov}
Let $\beta=0$, and let a runner start at rest at $p$. Let $X$ be a point at the distance $d\le s^2/(2\alpha)$ from $p$. (a) Show that he cannot reach $X$ before the time $\sqrt{2d/\alpha}$, and that pushing straight towards $X$ reaches it at this time. (b) Deduce that the minimum time to reach $X$, as a function of the starting point $p$ of a runner at rest, is not Lipschitz near $X$. (c) Can any push change the distance from a runner at rest to $X$ at a positive rate? Explain how the answer forces the behaviour found in (b).
\end{exercise}

\paragraph{Advanced.}

\begin{exercise}[The free parts are catenaries]\label{ex:catenary}
Let $\beta=0$, and consider a motion certified by Theorem~\ref{thm:cert}. On an arc where it does not touch the wall, show that $\dot\lambda=-e$, and that the effective push is $\alpha\lambda/|\lambda|$ wherever $\lambda\ne0$. Deduce that such an arc is a catenary with axis along $e$, or a segment parallel to $e$.
\end{exercise}

\begin{exercise}[The threshold with drag]\label{ex:threshold}
For a slide ending along $e$, the price of the speed limit is $M(\theta,0)\,\nu(\theta)$, with $M$ as in~\eqref{eq:M}, for $0\le\theta<90^\circ$~\cite[Lemma 5.1]{SaoudDaher2026}. Show that $M(\cdot,0)$ has exactly one zero in $(0,90^\circ)$, positive before it and negative after, and that this zero is $\varphi^*(k)$. Check $23.06^\circ$ for the player of our example.
\end{exercise}

\begin{exercise}[The price of velocity on a slide]\label{ex:certify}
Let $\beta=0$. Show that $\lambda=\bigl((1-\cos\theta)/\omega\bigr)\hat t(\theta)$, with $\theta=\varphi-\omega\tau$, satisfies $\dot\lambda=-e+(2\cos\theta-1)\,\nu(\theta)$.
\end{exercise}

\begin{exercise}[Certify a short slide]\label{ex:shortslide}
Let $\beta=0$ and $t<\varphi/\omega$, so that $\theta_t=\varphi-\omega t>0$. Show that $\lambda=\bigl((\cos\theta_t-\cos\theta)/\omega\bigr)\hat t(\theta)$ and $\eta=(2\cos\theta-\cos\theta_t)\,\nu(\theta)$ satisfy the conditions of Theorem~\ref{thm:cert} when $2\cos\varphi\ge\cos\theta_t$. Deduce the first part of Theorem~\ref{thm:slidetime} without drag.
\end{exercise}

\begin{exercise}[What the prices are worth]\label{ex:price}
Let $v^*$ be a motion from $v_0$ that is certified by $\lambda$ and $\eta$ as in Theorem~\ref{thm:cert} at the horizon $t$, and let $J(v_0)$ be its progress.
\begin{enumerate}[(a)]
\item Show that the best progress $J(v_0')$ from any $v_0'\in K$ at the horizon $t$ satisfies $J(v_0')\le J(v_0)+\langle\lambda(0),v_0'-v_0\rangle$. Deduce that if $J$ is differentiable at a velocity $v_0$ with $|v_0|<s$, its gradient there is $\lambda(0)$.
\item A faster runner has the top speed $s'>s$, and the same $\alpha$ and $\beta$. Show that his best progress from $v_0$ at the horizon $t$ is at most $J(v_0)+(s'-s)\int_0^t|\eta|\,d\tau$.
\item Let $\beta=0$, $v_0=s\nu(\varphi)$ with $\varphi\le60^\circ$, and $t\ge\varphi/\omega$. For the slide of Theorem~\ref{thm:rule}, compute $\lambda(0)$ and $\int_0^t|\eta|\,d\tau$. Evaluate them for $s=8$~m/s, $\alpha=4$~m/s$^2$, $\varphi=45^\circ$ and $t=6$~s, and explain them to a coach.
\item Let $\beta=0$ and $\varphi\le60^\circ$, and consider the short slide of Exercise~\ref{ex:shortslide}. Show that $H=\langle e,v\rangle+\alpha|\lambda|$ is constant along it, equal to $s\cos\theta_t$, and that the best progress grows with the horizon at the rate $s\cos\theta_t$. In the chain picture, what does the constancy of $H$ say about the tension?
\end{enumerate}
\end{exercise}

\begin{exercise}[Pitch control is optimistic]\label{ex:pitch}
Prove the lower bound of Remark~\ref{rem:pitch}, and explain why it fails at a point that the player passes during his delay.
\end{exercise}

\begin{exercise}[Same end, same time]\label{ex:sametime}
Let two motions from $v_0$ be optimal at their horizons $t_1\le t_2$, and let both end at the same velocity $\bar v$ with $|\bar v|=s$. Suppose that $\langle e,v\rangle<\langle e,\bar v\rangle$ along the second motion before $t_2$. Show that $t_1=t_2$. Why is the last assumption needed?
\end{exercise}

\paragraph{Challenge.}

\begin{exercise}[The best turn is a shortest path]\label{ex:geodesic}
Let $\beta=0$, so that $\omega=\alpha/s$. For a curve $c$ in $K$, let $W(c)=\int_c\bigl(s-\langle e,x\rangle\bigr)\,d\ell(x)$ be its length weighted by the distance to the line $\langle e,x\rangle=s$.
\begin{enumerate}[(a)]
\item A motion moves its velocity along a curve $c$ from $v_0$ to $se$ with $|\dot v|=\alpha$, and then keeps the velocity $se$. The curve has the length $L$, and the motion follows it in the time $L/\alpha\le t$. Show that its progress at the time $t$ is $st-W(c)/\alpha$. So, among these motions, the best turn is a shortest path from $v_0$ to $se$ in $K$ for $W$.
\item Show that the free parts of the shortest paths are catenaries.
\item Let $v_0=s\nu(\varphi)$. Replace the arc of angles $[\varphi-\psi,\varphi]$ of the slide by its chord, and derive the change of progress stated in Section~\ref{sec:rule}. Why do short straight cuts pay only beyond $\arccos(1/3)$, while bent cuts pay beyond $60^\circ$?
\end{enumerate}
\end{exercise}

\begin{exercise}[The runner who does not know when the ball arrives]\label{ex:arrival}
A defender rarely knows when the pass will come. Suppose that the ball arrives at a random time $T$ with a finite mean, and that the runner wants the largest expected progress along $e$ at that time. He learns nothing before $T$, so he chooses his motion in advance.
\begin{enumerate}[(a)]
\item Show that the expected progress is $\int_0^\infty S(\tau)\langle e,v(\tau)\rangle\,d\tau$, where $S(\tau)$ is the probability that the ball has not arrived by the time $\tau$. In the chain picture of Section~\ref{sec:chain}, what does $S$ change? What is $S$ for a known horizon $t$?
\item From now on let $T$ be exponential with mean $1/\rho$, so that $S(\tau)=e^{-\rho\tau}$. Show that Theorem~\ref{thm:cert} holds for this objective on $[0,\infty)$, with condition (i) replaced by $\dot\lambda=\beta\lambda-e^{-\rho\tau}e+\eta$, when $\lambda$ vanishes after some time and $\eta$ is integrable.
\item Let $\beta=0$, $v_0=s\nu(\varphi)$ and $\xi=\rho/\omega$. For the slide followed by the straight run, show that the price of the speed limit on the slide is $\eta=e^{-\xi\varphi}N_\xi(\theta)\,\nu(\theta)/(1+\xi^2)$, where
\[
N_\xi(\theta)=e^{\xi\theta}\bigl((2+\xi^2)\cos\theta-\xi\sin\theta\bigr)-1 .
\]
Deduce that the slide is the only motion with the largest expected progress when $\varphi\le\varphi^*(\xi)$, the zero of $N_\xi$ in $(0,90^\circ)$.
\item Bend the slide as in Proposition~\ref{prop:bend}, and run straight after it. Show that the expected progress changes by
\[
-\frac{\varepsilon s}{\alpha}\,\frac{e^{-\xi\varphi}}{1+\xi^2}\int_0^\varphi h(\theta)\,N_\xi(\theta)\,d\theta+O(\varepsilon^2),
\]
and deduce that the slide is not optimal when $\varphi>\varphi^*(\xi)$.
\item Show that $\varphi^*(\xi)$ increases from $60^\circ$ to $90^\circ$ as $\xi$ grows. Compute it for the runner without drag of Section~\ref{sec:model} when the ball arrives after 2~s on average, and explain the result to a coach.
\item With drag, show that (c) and (d) hold with $N_\xi$ replaced by
\[
N_{k,\xi}(\theta)=e^{\xi\theta}\bigl((2+k^2+\xi^2)\cos\theta-(k+\xi)(1+k\xi)\sin\theta\bigr)-(1+k^2),
\]
and with $\alpha$ replaced by $a_\perp$ in (d). Show that the threshold lies strictly between $\varphi^*(k)$ and $\gamma$. Which of the two angles does a ball that may come very late give, and which a ball that comes at once?
\item Exponential arrivals are special. Let $\beta=0$, $s=\alpha=1$ and $\varphi=75^\circ$. Compare a known horizon $0.1$ with a random arrival at $0.05$ with probability $39/40$ and at $2.05$ with probability $1/40$, which has the same mean. Show that the slide is the only optimal motion in the first case, and that it is not optimal in the second. What does the mean arrival time decide, and what does it not?
\end{enumerate}
\end{exercise}

\section{What the Full Theory Adds}
\label{sec:conclusion}

This article presents part of the theory of~\cite{SaoudDaher2026} for teaching. In~\cite{SaoudDaher2026}, we prove the certificate for any convex sets of pushes and velocities, and we find the optimal motion from every velocity, in every direction and at every horizon. Once the turn is complete, the reach grows by discs, like a wave front. We also find the minimum time to far targets, whose Hamilton--Jacobi equation is the first integral $H$ of Exercise~\ref{ex:price}(d), extended to the drag. Finally, we use the reach to compare pressing and retreating after the ball is lost. In a simplified example with exact data, the computed bounds favour pressing, but tracking errors of realistic size leave the comparison undecided. For the sweeping process we refer the reader to~\cite{Moreau1977,Brezis1973}, and to~\cite{ColomboPalladino2016} for its minimum time. For optimal control with state constraints we refer to~\cite{Maurer1977,HartlSethiVickson1995,FrankowskaKaskosz1988}.

Our conclusions are statements about a simple model. Its push does not weaken with speed, turning costs no grip, and its three parameters are not fitted to data. The $60^\circ$ rule, the sliding horizon and the cube law of small turns are predictions of the model that tracking data could test.

\appendix
\section{Computing the Turns}
\label{app:code}

A short Python code, with NumPy and SciPy, is provided as supplementary material. It computes the threshold $\varphi^*(k)$ with a root finder, and the time lost by keeping top speed and by the best turn. It also computes the window, the first touch of a pass and the sliding horizon $t_{\rm slide}(\varphi)$, and it draws the figures. The best turn through a large angle needs the optimal motions of~\cite{SaoudDaher2026}: an arc inside the disc, followed by a slide. The code finds it by shooting. From a trial junction on the speed limit, it integrates the motion and its price backwards in time. It then adjusts the angle and the time of the junction until the backward motion reaches the initial velocity. The research code of~\cite{SaoudDaher2026} then checks the conditions of Theorem~\ref{thm:cert} along the computed motion, and compares its progress with a direct discretization of the problem. Further scripts check the other numbers of the article and of the guide.

\section*{Acknowledgments}
The authors used Claude (Anthropic, Claude Opus 5.5) to help edit the text and to check the numerical computations. Claude also helped to build the Python code that performs the computations. Every figure is drawn by this code from computed values. No figure, image or data was generated by an AI tool. The authors confirm the originality and accuracy of the content and take full responsibility for the paper. The authors received no funding for this work.

\bibliographystyle{abbrv}
\bibliography{refs}

\end{document}